\documentclass[12pt]{amsart}
\usepackage[a4paper, margin=1in]{geometry}
\usepackage{macros}
\setlist[itemize]{leftmargin=1.5em,itemsep=3pt,topsep=4pt}
\allowdisplaybreaks

\title[Induced packing treewidth IV]{Induced packing treewidth IV.\\ Finding sparse induced subgraphs}

\author{Amir Nikabadi$^{\natural}$}\thanks{$^{\natural}$IT University of Copenhagen, Denmark (\texttt{amir@itu.dk})}
\author{Paweł Rzążewski$^{\parallel}$}\thanks{$^{\parallel}$Warsaw University of Technology, Poland (\texttt{pawel.rzazewski@pw.edu.pl}). Supported by the National Science Centre grant 2024/54/E/ST6/00094.}

\date{}

\begin{document}
\begin{titlepage}

\begin{abstract}
Induced packing treewidth and its branch-decomposition analogue, induced packing branchwidth, aim to unify classes defined by forbidden induced subgraphs with classes defined by the existence of structured tree or branch decompositions.
For a family $\mathcal H$ of graphs, the induced $\mathcal H$-packing branchwidth of a graph $G$ is the minimum, over all branch decompositions of $G$, of the largest number of pairwise anticomplete induced copies of members of $\mathcal H$ that all cross a common cut displayed by the decomposition.
For $\mathcal H=\{P_2\}$, this is exactly sim-width, and all $P_t$-free graphs have induced $P_t$-packing branchwidth $0$.

We study the complexity of \textsc{Maximum Independent Set} (\textsc{MIS}), \textsc{3-Coloring}, and their generalizations on such graphs, and prove the following.

\begin{itemize}
    \item If $\mathcal H$ is a family of connected graphs, none of which is a path, then \textsc{Maximum Independent Set} and \textsc{3-Coloring} are $\mathsf{NP}$-hard on graphs of bounded induced $\mathcal H$-packing treewidth, and hence also bounded induced $\mathcal H$-packing branchwidth.
    This answers a question of Bodlaender, Fomin, and Korhonen [SODA~2026] concerning the tractability of \textsc{MIS} in classes of bounded induced $\mathcal C$-packing treewidth, where $\mathcal{C}$ is the family of all cycles.
    \item For all fixed $t\ge2$ and $k$, on graphs of induced $P_t$-packing branchwidth at most $k$, \textsc{List 3-Coloring} can be solved in quasipolynomial time, and so can the problem of finding a maximum-weight induced subgraph of treewidth at most $r$ that satisfies a fixed $\mathsf{CMSO}_2$ sentence, for every fixed $r$. This generalizes the quasipolynomial-time algorithms for these problems known for $P_t$-free graphs, for \textsc{Maximum Weight Independent Set} on graphs of bounded induced $P_4$-packing treewidth and on graphs of bounded sim-width, and for \textsc{List 3-Coloring} on graphs of bounded induced $P_5$-packing treewidth.
\end{itemize}

Consequently, for a family $\mathcal H$ of connected graphs, \textsc{Maximum Independent Set} and \textsc{3-Coloring} can be solved in quasipolynomial time on graphs of bounded induced $\mathcal H$-packing treewidth if $\mathcal H$ contains a path, and they are $\mathsf{NP}$-hard otherwise.
\end{abstract}

\maketitle
\thispagestyle{empty}
\vspace{-0.5cm}
\hypersetup{linkcolor=red!50!black}
\tableofcontents

\paragraph{AI disclosure.}
All ideas and results in this paper are the product of human authorship.
Claude Opus 5.5 was used to polish the write-up and to check for typos.
The authors take full responsibility for the content of the paper.
\thispagestyle{empty}
\end{titlepage}
\newpage\setcounter{page}{1}

\section{Introduction}\label{sec:introduction}

Many fundamental graph problems are $\mathsf{NP}$-hard, so a central
question in algorithmic graph theory asks which restrictions on the
input make them tractable. Two problems have served as benchmarks for
this question. In \textsc{Maximum Weight Independent Set} (\MWIS), we
are given a graph $G$ with a weight function
$\wei\colon V(G)\to\mathbb{Q}_{\ge0}$, and we look for an independent
set of $G$ of maximum total weight; \textsc{Maximum Independent Set}
(\MIS) is its unweighted variant. In \lcol{3}, we are given a graph $G$
and a list assignment $L\colon V(G)\to2^{\{1,2,3\}}$, and we ask for a
proper coloring of $G$ that assigns to every vertex $v$ a color from
$L(v)$; \col{3} is the special case in which every list is
$\{1,2,3\}$. Both \MIS and \col{3} are
$\mathsf{NP}$-hard~\cite{karp1972reducibility,GareyJohnsonStockmeyer1976}.

\paragraph{Forbidden induced subgraphs}
A well-studied way of restricting the input is to forbid induced
subgraphs. For a graph $H$, a graph is \emph{$H$-free} if it contains
no induced copy of $H$. An important case is that of $P_t$-free graphs,
where $P_t$ is the path on $t$ vertices. For example, \MWIS can be
solved in polynomial time on $P_5$-free
graphs~\cite{DBLP:conf/soda/LokshantovVV14} and on $P_6$-free
graphs~\cite{DBLP:journals/talg/GrzesikKPP22}, and in quasipolynomial
time, that is, in time $2^{(\log n)^{\Oh(1)}}$ on $n$-vertex graphs, on
$P_t$-free graphs for every fixed
$t$~\cite{DBLP:conf/focs/GartlandL20,pilipczuk2021quasi}.

In fact, far more general problems are tractable on $P_t$-free graphs.
Fix an integer $r$ and a \CMSO
sentence\footnote{\CMSO is the extension of the monadic second-order
logic of graphs, with quantification over vertices, edges, and sets of
vertices and of edges, by predicates that test the size of a set
modulo a fixed integer; see, e.g.,~\cite{Courcelle1990}.} $\psi$. The
$(\tw \leq r,\psi)$-\MWIS problem is defined as follows.

\problemTask{$(\tw \leq r,\psi)$-\MWIS}%
{A graph $G$ equipped with a weight function $\wei \colon V(G) \to \mathbb{Q}_{\ge0}$.}
{Find a set $X \subseteq V(G)$ such that
\begin{itemize}
\item $G[X]$ is of treewidth at most $r$,
\item $G[X] \models \psi$,
\item $X$ is of maximum weight subject to the conditions above,
\end{itemize}
or conclude that no such set exists.}

For $r=0$ and a sentence $\psi$ that holds in every graph, this is
exactly \MWIS. Other special cases include \textsc{Maximum Weight
Induced Forest} (equivalently, \textsc{Feedback Vertex Set}) and
\textsc{Maximum Weight Induced Matching}. The
$(\tw\le r,\psi)$-\MWIS problem can be solved in polynomial
time on $P_5$-free graphs~\cite{DBLP:journals/siamcomp/AbrishamiCPRS24}
and on $P_6$-free graphs~\cite{DBLP:journals/talg/ChudnovskyMPPR26},
and in quasipolynomial time on $P_t$-free graphs for every fixed
$t$~\cite{DBLP:conf/stoc/GartlandLPPR21}.
Similarly, \lcol{3} can be solved in polynomial time on $P_7$-free
graphs~\cite{DBLP:journals/combinatorica/BonomoCMSSZ18}, and in
quasipolynomial time on $P_t$-free graphs for every fixed
$t$~\cite{pilipczuk2021quasi}.

For connected graphs $H$, the restriction to paths is necessary already
for \col{3}. Indeed, a connected graph $H$ that is not a path contains a
cycle or an induced copy of the claw $K_{1,3}$, and
\col{3} is $\mathsf{NP}$-hard both on graphs of girth at least $g$, for
every fixed $g$~\cite{DBLP:journals/cpc/Emden-WeinertHK98}, and on
claw-free
graphs~\cite{DBLP:journals/siamcomp/Holyer81a,DBLP:journals/jal/LevenG83}.

\paragraph{Decomposition-based parameters}
Another way of restricting the input is to require that it admits a
decomposition of a certain kind. The most successful example is
treewidth~\cite{bertele1972nonserial,halin1976sfunctions,robertson1986graph},
which measures how well a graph can be decomposed into small bags
arranged in a tree; see~\cref{sec:prelim}. Up to a constant factor,
treewidth is equal to branchwidth, which is defined via branch
decompositions of the edge set~\cite{RobertsonSeymour1991}. Treewidth is of great
importance in algorithm design: many problems can be solved efficiently
on graphs of bounded treewidth, and in particular every property
expressible in \CMSO can be tested in linear time on such
graphs~\cite{Courcelle1990,Bodlaender1996}; see
also~\cite[Chapter~7]{cygan2015parameterized}. The drawback of
treewidth is that it is very restrictive. In particular, graphs of
bounded treewidth are sparse, as every graph $G$ satisfies
$|E(G)|\le\tw(G)\cdot|V(G)|$. For example, complete graphs and complete
bipartite graphs have unbounded treewidth, even though \MWIS and
\lcol{3} are easy on them.

As a remedy, several parameters were introduced that allow bags, or
cuts, to be large, as long as their structure is simple. One line of
research considers tree decompositions. The \emph{tree-independence
number} $\treealpha$~\cite{yolov2018minor,dallard2024treewidthII}
bounds the independence number of every bag, and the \emph{induced
matching treewidth}
$\treemu$~\cite{yolov2018minor,DBLP:journals/jcss/LimaMMORS26} bounds,
for every bag, the size of an induced matching all of whose edges
intersect that bag. Another line considers branch decompositions.
\emph{Mim-width}~\cite{vatshelle2012new} and
\emph{sim-width}~\cite{KangKwonStrommeTelle2017} bound, for every cut
displayed by the decomposition, the size of an induced matching of the
bipartite graph formed by the edges crossing the cut, and the size of
an induced matching of the whole graph all of whose edges cross the
cut, respectively. For each of these parameters, many problems are
known to be tractable on graphs where it is
bounded~\cite{yolov2018minor,DBLP:journals/jcss/LimaMMORS26,vatshelle2012new,KangKwonStrommeTelle2017,MunaroYang2023}.

There are also general results in the spirit of Courcelle's theorem.
Lima, Milani\v{c}, Mur\v{s}i\v{c}, Okrasa, Rz\k{a}\.{z}ewski, and
\v{S}torgel~\cite{DBLP:journals/jcss/LimaMMORS26} showed that, for every
fixed $r$ and $\psi$, $(\tw\le r,\psi)$-\MWIS can be solved in
polynomial time on graphs of bounded tree-independence number; see
also Lokshtanov, Pilipczuk, and
Rz\k{a}\.{z}ewski~\cite{LPR2026}. Lima et al.\ conjectured that the
same holds for bounded induced matching treewidth, and this was
confirmed by Bodlaender, Fomin, and Korhonen~\cite{BFK}. For
mim-width, Bergougnoux, Dreier, and Jaffke~\cite{BDJ2023} proved a
meta-theorem for a logic that captures many problems, provided that a
branch decomposition of bounded mim-width is given. Less is known for
sim-width: Bergougnoux, Korhonen, and Razgon~\cite{BKR} showed that
\MWIS can be solved in quasipolynomial time on graphs of bounded
sim-width, even without a decomposition.

In the conclusion of their paper, Bodlaender, Fomin, and
Korhonen~\cite{BFK} asked whether similar algorithmic results hold if,
instead of induced matchings, which are pairwise anticomplete copies
of $P_2$, one counts pairwise anticomplete induced copies of $P_3$, or
of cycles, that intersect a bag.

\paragraph{Induced packing treewidth}
In the first paper of this series~\cite{nikabadi2026induced}, we
introduced induced packing treewidth, a common generalization of
the tree-decomposition-based parameters above and of classes defined
by forbidden induced subgraphs. For a family $\cH$ of graphs, an
\emph{induced $\cH$-packing} in a graph $G$ is a set of pairwise
anticomplete induced subgraphs of $G$, each isomorphic to a member of
$\cH$. For a tree decomposition $\cT$ of $G$, let $\pi_{\cH}(G,\cT)$ be
the largest size of an induced $\cH$-packing in $G$ whose members all
intersect a common bag of $\cT$. The \emph{induced $\cH$-packing
treewidth} $\treepi_{\cH}(G)$ of $G$ is the minimum of
$\pi_{\cH}(G,\cT)$ over all tree decompositions $\cT$ of $G$. For a
single graph $H$, we write $H$ instead of $\{H\}$. Formal definitions
are given in~\cref{sec:prelim}.

This notion covers both tree-independence number and induced matching
treewidth, as $\treepi_{P_1}=\treealpha$ and $\treepi_{P_2}=\treemu$.
On the other hand, every $H$-free graph $G$ satisfies
$\treepi_H(G)=0$, and more generally, if $G$ has no induced
$H$-packing of size $k+1$, then $\treepi_H(G)\le k$.
With this terminology, the question of Bodlaender, Fomin, and Korhonen
can be stated as follows.

\begin{question}[Bodlaender, Fomin, and Korhonen~\cite{BFK}]\label{q:bfk}
Let $\cC$ be the family of all cycles, let $\cH\in\{\{P_3\},\cC\}$, and
let $k$ be fixed. Can \MWIS be solved in polynomial time on graphs $G$
given together with a tree decomposition $\cT$ such that
$\pi_{\cH}(G,\cT)\le k$?
\end{question}

In~\cite{nikabadi2026induced}, we showed that if $\cH$ contains a path
on at most four vertices, in particular if $\cH=\{P_3\}$, then \MWIS
can be solved in quasipolynomial time on graphs of bounded
$\treepi_{\cH}$, even if no decomposition is given. Similarly, \lcol{3}
can be solved in quasipolynomial time on graphs of bounded
$\treepi_{\cH}$ if $\cH$ contains a path on at most five vertices. For
the family $\cC$ of all cycles, we obtained weaker results: on graphs of
bounded $\treepi_{\cC}$, \MWIS admits a quasipolynomial-time
approximation scheme (QPTAS), and both \MWIS and \lcol{3} can be
solved in subexponential time.

\paragraph{Induced packing branchwidth}
The second paper of this series~\cite{nikabadiII} studies structural
consequences of bounded induced packing treewidth. In the third
paper~\cite{NRIII}, we introduced the analogous parameter for branch
decompositions. A \emph{branch decomposition} of a graph $G$ is a tree
in which every internal node has degree three and whose leaves
correspond bijectively to the vertices of $G$. Deleting an edge of the
tree splits its leaves, and hence $V(G)$, into two sides, and the
resulting partition is a cut \emph{displayed} by the decomposition. A
subgraph of $G$ \emph{crosses} a cut if it intersects both sides. The
\emph{induced $\cH$-packing branchwidth} $\branchpi_{\cH}(G)$ of $G$ is
the minimum, over all branch decompositions of $G$, of the largest size
of an induced $\cH$-packing whose members all cross a common displayed
cut.

Since an induced copy of $P_2$ crosses a cut if and only if its edge
does, we have $\branchpi_{P_2}=\simw$. Thus induced packing
branchwidth is a further generalization, which also captures
sim-width. Moreover, if every member of $\cH$ is connected, then every
graph $G$ satisfies
\[
 \branchpi_{\cH}(G)\le\min\{\simw(G),\treepi_{\cH}(G)\};
\]
see~\cite[Lemma~2.6(3)]{NRIII}. In particular, graphs of bounded
sim-width and graphs of bounded $\treepi_{\cH}$ both have bounded
$\branchpi_{\cH}$. Also, for $t\ge2$, a graph $G$ satisfies
$\branchpi_{P_t}(G)=0$ if and only if it is
$P_t$-free~\cite[Lemma~2.6(1)]{NRIII}.

\paragraph{Our results}
In this paper, we study the complexity of \MWIS, \lcol{3}, and their
generalizations on graphs of bounded induced packing treewidth and
branchwidth. First, we show the following.

\begin{restatable}{theorem}{thmhard}\label{thm:hard}
Let $\cH$ be a family of connected graphs, none of which is a path.
Then \MIS and \col{3} are $\mathsf{NP}$-hard on graphs $G$
satisfying $\treepi_{\cH}(G)\le2$.
\end{restatable}

Every cycle is connected and none is a path, so \cref{thm:hard} applies
to the family $\cC$ of all cycles. The hard instances for \MIS, due to
Bonnet and Chang~\cite[Section~3]{BonnetChang2026}, are constructed
together with their embeddings into loom grids, defined
in~\cref{sec:hardness}. The tree decomposition from the proof
of~\cref{lem:loom-treepi}, whose bags are the unions of pairs of
consecutive columns, can be read off from such an embedding. Hence,
unless $\mathsf{P}=\mathsf{NP}$, \cref{thm:hard} answers the part
of~\cref{q:bfk} about cycles in the negative, even for $k=2$. Recall
that, in contrast, \MWIS admits a QPTAS on graphs of bounded
$\treepi_{\cC}$~\cite{nikabadi2026induced}.

\Cref{thm:hard} also shows that bounding $\treepi_H$ behaves very
differently from excluding $H$. For example, \MWIS can be solved in
polynomial time on claw-free
graphs~\cite{DBLP:journals/jct/Minty80,DBLP:journals/dam/Sbihi80}, but
\MIS is $\mathsf{NP}$-hard on graphs $G$ with
$\treepi_{K_{1,3}}(G)\le2$. Since
$\branchpi_{\cH}\le\treepi_{\cH}$ for every family $\cH$ of connected
graphs, the hardness also holds on graphs $G$ with
$\branchpi_{\cH}(G)\le2$.

On the other hand, we show that paths do lead to tractability, even for
branch decompositions.

\begin{restatable}{theorem}{thmalgos}\label{thm:algos}
Fix $t\ge2$ and $k \geq 0$. Each of the following problems can be solved
in quasipolynomial time on graphs $G$ satisfying
$\branchpi_{P_t}(G)\le k$:
\begin{enumerate}
\item\label{item:alg-cmso}
$(\tw\le r,\psi)$-\MWIS, for every fixed integer $r\ge0$ and \CMSO sentence $\psi$,
\item\label{item:alg-list3}
\lcol{3}.
\end{enumerate}
\end{restatable}

Let us discuss some consequences of~\cref{thm:algos}. Every $P_t$-free
graph $G$ satisfies $\branchpi_{P_t}(G)=0$. Hence, \cref{thm:algos}
generalizes the quasipolynomial-time algorithms on $P_t$-free graphs for
$(\tw\le r,\psi)$-\MWIS~\cite{DBLP:conf/stoc/GartlandLPPR21} and
for \lcol{3}~\cite{pilipczuk2021quasi}. For $t=2$, since
$\branchpi_{P_2}=\simw$, it extends the quasipolynomial-time algorithm
for \MWIS on graphs of bounded sim-width~\cite{BKR} to
$(\tw\le r,\psi)$-\MWIS and \lcol{3}. Finally, since
$\branchpi_{P_t}\le\treepi_{P_t}$, \cref{thm:algos} applies to graphs
of bounded $\treepi_{P_t}$ for every $t$. This extends the
quasipolynomial-time algorithms of~\cite{nikabadi2026induced} for
\MWIS and \lcol{3}, which require $\cH$ to contain a path on at most
four and at most five vertices, respectively.

Together, \cref{thm:hard,thm:algos} give the following dichotomy for
every family $\cH$ of connected graphs, unless all problems in
$\mathsf{NP}$ can be solved in quasipolynomial time. If $\cH$
contains a path, then
$(\tw\le r,\psi)$-\MWIS and \lcol{3} can be solved in
quasipolynomial time on graphs of bounded $\treepi_{\cH}$. Indeed, if
$P_t\in\cH$, then $\treepi_{P_t}\le\treepi_{\cH}$, and we may assume
that $t\ge2$, as $\treepi_{P_2}\le\treepi_{P_1}$. Otherwise, \MIS and
\col{3} are $\mathsf{NP}$-hard on graphs $G$ with
$\treepi_{\cH}(G)\le2$.

We emphasize that the algorithms of~\cref{thm:algos} do not need a
branch decomposition as part of the input. Following Bergougnoux,
Korhonen, and Razgon~\cite{BKR}, they find suitable branching choices
by exhaustive search.

\paragraph{Organization}
\Cref{sec:prelim} contains the preliminaries. In~\cref{sec:hardness},
we prove~\cref{thm:hard} by showing that induced subgraphs of loom
grids, on which \MIS~\cite{BonnetChang2026} and
\col{3}~\cite{CzyzewskaMPR2026} are $\mathsf{NP}$-hard, have induced
$\cH$-packing treewidth at most $2$. In~\cref{sec:algos2}, we
prove~\cref{thm:algos}. Both algorithms are recursive branching
algorithms that, at every step, either exclude or select a vertex, or a
vertex and a color. Their key ingredient is~\cref{lem:br-depth}: if
$\branchpi_{P_t}$ is bounded, then $\Oh(\log n)$ selections suffice to
split an instance with $n$ vertices into components with at most
$5n/6$ vertices each. Its proof combines a balanced cut displayed by a
branch decomposition with the path argument of
Gy\'arf\'as~\cite{gyarfas1987problems} and a potential argument in the
spirit of~\cite{pilipczuk2021quasi}. For
$(\tw\le r,\psi)$-\MWIS, we combine the branching with the
representative families of Lokshtanov, Pilipczuk, and
Rz\k{a}\.{z}ewski~\cite{LPR2026}.

\section{Preliminaries}\label{sec:prelim}

For a positive integer $n$, by $[n]$ we denote the set $\{1,\ldots,n\}$.
For a set $X$, by $2^X$ we denote the family of all subsets of $X$.
%Let $f\colon D\to R$ be a function and let $A\subseteq D$.
%The \emph{restriction of $f$ to $A$}, denoted by $f|_{A}$, is the function $f|_{A}\colon A\to R$ defined by
%$f|_{A}(x):=f(x)$ for all $x\in A.$

\paragraph{Graphs}
Throughout the paper, graphs have finite vertex sets, no loops, and no parallel edges.
Let $G$ be a~graph with vertex set $V(G)$ and edge set $E(G)$.
For $X \subseteq V(G)$, we denote the subgraph of $G$ \emph{induced by $X$} as $G[X]$,
that is, $G[X] = (X, \{uv \mid u, v \in X \mbox{ and } uv \in E(G) \})$,
and we write $G-X$ for $G[V(G) \setminus X]$.
For a graph $H$, an \emph{induced copy of $H$} in $G$ is an induced subgraph of $G$ isomorphic to $H$, and $G$ is \emph{$H$-free} if it contains no induced copy of $H$.

By $N_G(v)$ we denote the set of neighbors of a vertex $v$ in $G$, and we use $N_G[v]$ for $N_G(v) \cup \{v\}$.
For a set $X \subseteq V(G)$, we define $N_G[X] = \bigcup_{v \in X} N_G[v]$ and $N_G(X) = N_G[X] \setminus X$.
Two disjoint sets $X,Y \subseteq V(G)$ are \emph{complete} (resp., \emph{anticomplete}) if all (resp., no) edges between them exist. Analogously, we say that a vertex is (anti)complete to a set.
For a vertex $v$, we write $v$ instead of $\{v\}$.

For a nonempty graph $G$, we denote by $\delta(G)$ its minimum degree, and its \emph{degeneracy} is $\dgn(G)=\max\{\delta(G[X])\mid\varnothing\ne X\subseteq V(G)\}$. Deleting successively a vertex of minimum degree and counting each edge when its first end is deleted gives $|E(G)|\le\dgn(G)\cdot|V(G)|$.
By $\alpha(G)$ we denote the size of a largest independent set in $G$.

\paragraph{Weighted graphs and balanced separators.}
A \emph{weighted graph} is a pair $(G,\wei)$ where $G$ is a graph and $\wei:V(G)\to\mathbb Q_{\ge0}$ is a weight function; we also call such a $\wei$ a \defn{vertex-weighting} of $G$. For a set $X\subseteq V(G)$, we write $\wei(X)=\sum_{v\in X}\wei(v)$, and we write $\wei(G):=\wei(V(G))$.

For a weighted graph $(G,\wei)$, a set $X\subseteq V(G)$ is a \emph{$1/2$-balanced separator} of $(G,\wei)$ if every component of $G-X$ has weight at most $\wei(G)/2$.

\paragraph{Tree decompositions}
For a graph $G$, a \emph{tree decomposition} of $G$ is a pair $(T,\beta)$, where $T$ is a tree and $\beta \colon V(T) \rightarrow 2^{V(G)}$ is a map with the following properties:
\begin{itemize}
    \item For every $v \in V(G)$, there exists $x \in V(T)$ such that $v \in \beta(x)$.
    \item For every $uv \in E(G)$, there exists $x \in V(T)$ such that $u, v \in \beta(x)$.
    \item For every $v \in V(G)$, the subgraph of $T$ induced by $\{x \in V(T) \mid v \in \beta(x)\}$ is connected.
\end{itemize}
For every $x \in V(T)$, we refer to $x$ as a \emph{node} of $T$, and to $\beta(x)$ as a \emph{bag} of $(T, \beta)$.
The \emph{width} of a tree decomposition $(T, \beta)$ is $\max_{x\in V(T)} |\beta(x)|-1$.
The \emph{treewidth} of $G$, denoted by $\tw(G)$, is the minimum width of a tree decomposition of $G$.
Every nonempty graph $G$ satisfies $\dgn(G)\le\tw(G)$. Indeed, for $\varnothing\ne X\subseteq V(G)$, take a tree decomposition of $G[X]$ of width at most $\tw(G)$ (e.g., restrict the bags of one for $G$) with the fewest nodes. If it has a single bag, every vertex has all its neighbors in that bag. Otherwise a leaf bag is not contained in its neighboring bag, so it contains a vertex lying in no other bag, and all neighbors of this vertex lie in the leaf bag. Hence $\delta(G[X])\le\tw(G)$. Consequently, every graph $G$ satisfies $|E(G)|\le\tw(G)\cdot|V(G)|$.
The \emph{independence number} of a tree decomposition $(T, \beta)$ of $G$ is $\max_{x\in V(T)} \alpha(G[\beta(x)])$. The \emph{tree-independence number} of $G$, denoted $\treealpha(G)$, is the minimum independence number of a tree decomposition of $G$.

Every tree decomposition of a weighted graph $(G,\wei)$ has a bag that is a $1/2$-balanced separator of $(G,\wei)$ (see, e.g.,~\cite[Lemma~7.19]{cygan2015parameterized}).
%The
%following is due to~\cite[Lemma~7.1]{chudnovsky2026tree}. Note that this result is stated for normalized vertex-weightings, i.e., those with
%$\wei(G)=1$.

%\begin{lemma}[Chudnovsky, Hajebi, Lokshtanov, and Spirkl~\cite{chudnovsky2026tree}]\label{lem:sep-vs-ta}
%Let $G$ be a graph, let $\delta \in [1/2 , 1)$, and let $m$ be a positive integer. If for every normalized
%vertex-weighting $\wei$ of $G$, there is a $\delta$-balanced separator $Z_{\wei}$ of $(G,\wei)$ with $\alpha(Z_{\wei}) \leq m$, then $\treealpha(G) \leq \frac{3-\delta}{1-\delta}m$.
%\end{lemma}

\paragraph{Induced packings}
Induced packings and induced packing treewidth were defined in~\cite{nikabadi2026induced}.
Let $G$ be a graph, let $\cH$ be a family of graphs, and let $X \subseteq V(G)$.
An \emph{induced $\cH$-packing} in $G$ is a set of pairwise anticomplete induced subgraphs of $G$, each isomorphic to a member of $\cH$.
An induced subgraph of $G$ is \emph{$X$-rooted} if its vertex set intersects $X$, and an induced $\cH$-packing is \emph{$X$-rooted} if all its members are $X$-rooted.

The size of a largest $X$-rooted induced $\cH$-packing in $G$ is denoted by $\pi_{\cH}(G,X)$.
For a tree decomposition $\cT=(T,\beta)$ of $G$, we define $\pi_{\cH}(G,\cT) = \max_{x \in V(T)} \pi_{\cH}(G, \beta(x))$.
The \emph{induced $\cH$-packing treewidth} of $G$ is $\treepi_{\cH}(G) = \min_{\cT} \pi_{\cH}(G,\cT)$, where the minimum is taken over all tree decompositions $\cT$ of $G$.

\paragraph{Branch decompositions}
Branch decompositions provide a common framework for several width
parameters that measure the complexity of cuts in a graph.
A \emph{cut} of $G$ is a pair $(A,B)$ with $A\subseteq V(G)$ and
$B=V(G)\setminus A$; the sets $A$ and $B$ are its
\emph{sides}.
A set of vertices, or a subgraph, of $G$ \emph{crosses} a cut if it meets both sides.
Let $G$ be a graph with at least two vertices. A \defn{branch decomposition} of $G$ is a
pair $\mathcal D=(T,\lambda)$, where $T$ is a subcubic tree in which
every internal node has degree three, and $\lambda$ is a
bijection from $V(G)$ to the set of leaves of $T$. Every edge $e\in E(T)$
\emph{displays} the cut $(A_e,B_e)$ of $G$ such that the two components
of $T-e$ contain respectively the leaves in $\lambda(A_e)$ and
$\lambda(B_e)$. The names of the two sides may be
interchanged.
Suppressing a node of degree two in a tree whose leaves are labeled
bijectively by $V(G)$ does not change the cuts of $G$ determined by its
edges in this way. Hence allowing such nodes, as some authors do,
changes none of the width parameters defined below.

Just as some bag of a tree decomposition is a $1/2$-balanced
separator, every branch decomposition displays a cut that splits the
weight in a balanced way.

\begin{lemma}[Nikabadi and Rz\k{a}\.{z}ewski~{\cite[Lemma~2.2]{NRIII}}]\label{lem:balanced-core}
Let $(G,\wei)$ be a weighted graph with at least two vertices such that
$\wei(v)\le2\wei(G)/3$ for every $v\in V(G)$, and let $(T,\lambda)$ be a
branch decomposition of $G$. Then some displayed cut $(A,B)$ satisfies
$\wei(A),\wei(B)\ge\wei(G)/3$.
In particular, for every $W\subseteq V(G)$ with $|W|\ge2$, some
displayed cut $(A,B)$ satisfies $|A\cap W|,|B\cap W|\ge\lceil|W|/3\rceil$.
\end{lemma}

\paragraph{Sim-width}
A matching $M$ of $G$ is \emph{induced} if every edge of $G$ with both
ends in $V(M)$ belongs to $M$.
The \emph{sim-width}~\cite{KangKwonStrommeTelle2017} $\simw(G)$ of a
graph $G$ with at least two vertices is the minimum, over all branch
decompositions $(T,\lambda)$ of $G$, of the largest size of an induced
matching of $G$ whose edges all cross one cut $(A_e,B_e)$ with
$e\in E(T)$. For graphs with at most one vertex, we set $\simw(G)=0$.

\paragraph{Induced packing branchwidth}
In branch decompositions, displayed cuts play the role of bags, and
subgraphs crossing a cut play the role of rooted subgraphs.
Let $\cH$ be a family of graphs.
The size of a largest induced $\cH$-packing in $G$ whose members all cross a cut $(A,B)$ is denoted by $\pi^{\times}_{\cH}(G;A,B)$.
The \emph{induced $\cH$-packing branchwidth} of a branch decomposition
$\cD=(T,\lambda)$ is
\[
  \branchpi_{\cH}(G,\cD)
  =\max_{e\in E(T)}\pi^{\times}_{\cH}(G;A_e,B_e),
\]
and the \emph{induced $\cH$-packing branchwidth} of $G$ is
\[
  \branchpi_{\cH}(G)
  =\min_{\mathcal{D}}\branchpi_{\cH}(G, \mathcal{D}),
\]
where the minimum is taken over all branch decompositions $\cD$ of $G$.
For graphs with at most one vertex, we set $\branchpi_{\cH}(G)=0$.

For a single graph $H$, we write $H$ instead of $\{H\}$ in all of the
notation above; for example, an \emph{induced $H$-packing} is a set of
pairwise anticomplete induced copies of $H$, and
$\branchpi_H=\branchpi_{\{H\}}$. In this paper, we mostly focus on
this setting.
An induced $P_2$-packing is an induced matching, and an induced copy of
$P_2$ crosses a cut exactly when its edge does. Hence
$\branchpi_{P_2}=\simw$.

\section{Hardness: Proof of~\texorpdfstring{\cref{thm:hard}}{Theorem \getrefnumber{thm:hard}}}\label{sec:hardness}
In this section, we show that for every family $\cH$ of connected graphs that contains no path, \MIS and \col{3} are $\mathsf{NP}$-hard on graphs of bounded $\treepi_{\cH}$, and hence of bounded $\branchpi_{\cH}$.

\thmhard*

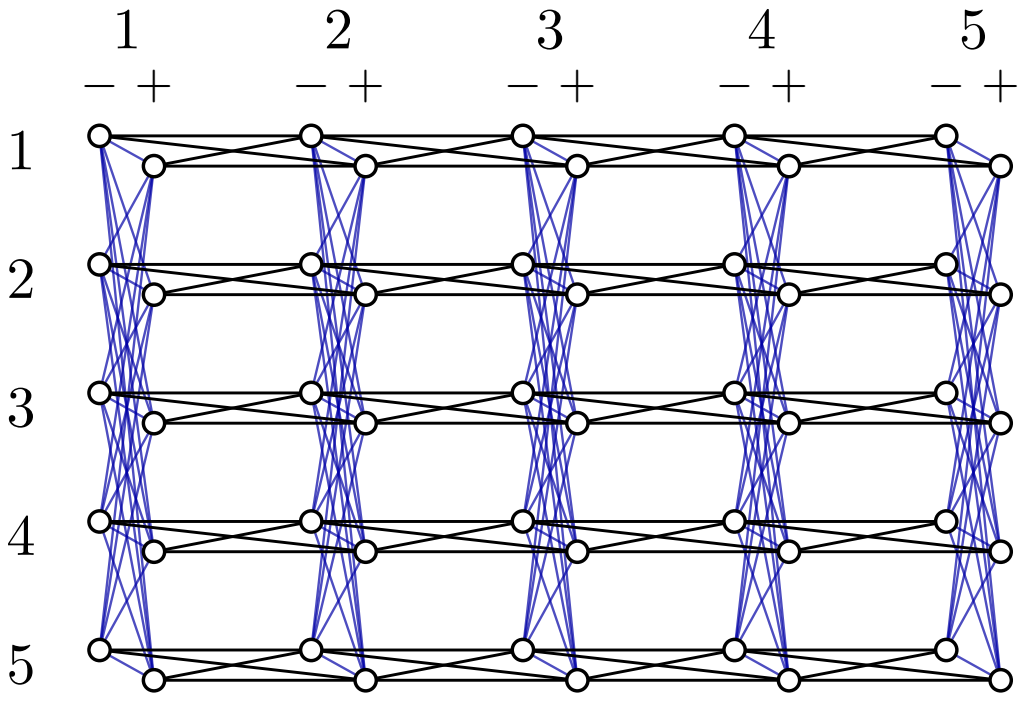
\begin{figure}[t]
\centering
\begin{tikzpicture}[
    x=1cm,y=1cm,
    vertex/.style={circle,draw=black,fill=white,inner sep=0pt,minimum size=4pt,line width=.65pt},
    vertical edge/.style={draw=blue!65!black,line width=.45pt,opacity=.7},
    horizontal edge/.style={draw=black,line width=.55pt},
    every node/.style={font=\small,inner sep=2pt},
]
    % The loom grid B_{5,5}: column labels, side labels, and vertex positions.
    \foreach \column in {1,...,5} {
        \node at ({1.4*(\column-1)},.8) {$\column$};
        \node[font=\scriptsize] at ({1.4*(\column-1)-.18},.43) {$-$};
        \node[font=\scriptsize] at ({1.4*(\column-1)+.18},.43) {$+$};
        \foreach \row in {1,...,5} {
            \coordinate (B-\row-\column-minus) at
                ({1.4*(\column-1)-.18},{-.85*(\row-1)+.10});
            \coordinate (B-\row-\column-plus) at
                ({1.4*(\column-1)+.18},{-.85*(\row-1)-.10});
        }
    }

    % Vertical edges join the two sides of each column.
    \foreach \column in {1,...,5} {
        \foreach \row in {1,...,5} {
            \foreach \otherrow in {1,...,5} {
                \draw[vertical edge] (B-\row-\column-minus)
                    -- (B-\otherrow-\column-plus);
            }
        }
    }

    % Horizontal edges join all vertices in consecutive cells of each row.
    \foreach \column in {1,...,4} {
        \pgfmathtruncatemacro{\nextcolumn}{\column+1}
        \foreach \row in {1,...,5} {
            \foreach \fromside in {minus,plus} {
                \foreach \toside in {minus,plus} {
                    \draw[horizontal edge] (B-\row-\column-\fromside)
                        -- (B-\row-\nextcolumn-\toside);
                }
            }
        }
    }

    % Draw vertices last so that edges do not pass through their interiors.
    \foreach \row in {1,...,5}
        \node at (-.7,{-.85*(\row-1)}) {$\row$};
    \foreach \column in {1,...,5} {
        \foreach \row in {1,...,5} {
            \node[vertex] at (B-\row-\column-minus) {};
            \node[vertex] at (B-\row-\column-plus) {};
        }
    }
\end{tikzpicture}
\caption{The loom grid $B_{5,5}$. Blue edges join the two sides of a
column, and black edges join vertices of the same row in consecutive
columns. Figure from Czy\.{z}ewska et al.~\cite{CzyzewskaMPR2026},
courtesy of the authors.}
\label{fig:loom}
\end{figure}

We will use the graphs constructed by Bonnet and
Chang~\cite{BonnetChang2026}, which are called \emph{loom grids}
in~\cite{CzyzewskaMPR2026}. For positive integers $r$ and $c$, the
loom grid $B_{r,c}$ has vertex set $[r]\times[c]\times\{-,+\}$, and
two vertices $(i,j,s)$ and $(i',j',s')$ are adjacent if and only if
either $j=j'$ and $s\ne s'$, or $i=i'$ and $|j-j'|=1$. We call $i$,
$j$, and $s$ the \emph{row}, the \emph{column}, and the \emph{side} of
$(i,j,s)$, respectively. Thus, every column induces a biclique between
its two sides, and all other edges join vertices of the same row in
consecutive columns; see \cref{fig:loom}.

\begin{theorem}[Bonnet and Chang~{\cite[Section~3]{BonnetChang2026}}; Czy\.{z}ewska, Masa\v{r}\'{\i}k, Pilipczuk, and Rz\k{a}\.{z}ewski~{\cite[Theorems~1.3 and~1.5]{CzyzewskaMPR2026}}]\label{thm:loom-hard}
\MIS and \textsc{3-Coloring} are $\mathsf{NP}$-hard on induced subgraphs of loom grids.
\end{theorem}

The following bound is based on the argument of Bonnet and
Chang~\cite[proof of Lemma~3.1]{BonnetChang2026}; see
also~\cite[Lemma~3.2]{CzyzewskaMPR2026}.

\begin{lemma}\label{lem:loom-treepi}
Let $\cH$ be a family of connected graphs, none of which is a path.
Then every induced subgraph $G$ of a loom grid satisfies
$\treepi_{\cH}(G)\le2$.
\end{lemma}

\begin{proof}
Let $G$ be an induced subgraph of $B_{r,c}$. As $B_{r,c}$ is an
induced subgraph of $B_{r,c+1}$, we may assume that $c\ge2$. For
$j\in[c]$, let $V_j$ be the set of vertices of $G$ in column $j$.
Since every edge of $G$ joins two vertices in the same column or in
consecutive columns, the path $x_1x_2\cdots x_{c-1}$ with bags
$\beta(x_j)=V_j\cup V_{j+1}$ is a tree decomposition of $G$.

Let $Q$ be an induced subgraph of $G$ isomorphic to a member of $\cH$. If no column
contained vertices of $Q$ on both sides, then all edges of $Q$ would
join consecutive columns, so $Q$, being connected, would lie in a
single row with at most one vertex in each column, and $Q$ would be a
path~\cite[Lemma~3.1(a)]{CzyzewskaMPR2026}. Thus, some column $m(Q)$
contains vertices of $Q$ on both sides, and hence every vertex of
$V_{m(Q)}$ belongs to $Q$ or has a neighbor in $Q$. Moreover, as $Q$
is connected, the columns containing vertices of $Q$ form an
interval.

Fix $j\in[c-1]$, and let $\calQ$ be an induced $\cH$-packing in $G$
whose members all meet $\beta(x_j)$. For distinct $Q,Q'\in\calQ$, the
copy $Q'$ is disjoint from and anticomplete to $Q$, so it has no
vertex in column $m(Q)$. In particular, $m(Q)\ne m(Q')$, and either
all columns containing vertices of $Q'$ are smaller than $m(Q)$, or
all of them are larger. Suppose that $|\calQ|\ge3$, and let
$Q_1,Q_2,Q_3\in\calQ$ satisfy $m(Q_1)<m(Q_2)<m(Q_3)$. Then all columns
containing vertices of $Q_1$ are smaller than $m(Q_2)$, and all
columns containing vertices of $Q_3$ are larger than $m(Q_2)$. As
both $Q_1$ and $Q_3$ meet $V_j\cup V_{j+1}$, we obtain
$j<m(Q_2)<j+1$, a contradiction. Therefore
$\pi_{\cH}(G,\beta(x_j))\le2$ for every $j\in[c-1]$, and
$\treepi_{\cH}(G)\le2$.
\end{proof}

Combining \cref{lem:loom-treepi} and \cref{thm:loom-hard} immediately yields \cref{thm:hard}.

\section{Algorithms: Proof of~\texorpdfstring{\cref{thm:algos}}{Theorem \getrefnumber{thm:algos}}}\label{sec:algos2}
%\section{Proof of~\cref{thm:algos}}\label{sec:algos2}

In this section, we prove the following theorem.

\thmalgos*

Both algorithms are recursive branching algorithms. A branching step
considers a choice, namely a vertex, or a vertex and a color, and
recurses on two kinds of branches: those that \emph{exclude} the
choice, and those that \emph{select} it. The key tool is \cref{lem:br-depth}: if
$\branchpi_{P_t}$ is bounded, then $\Oh(\log n)$ selections suffice to
split an instance on $n$ vertices into components with at most $5n/6$
vertices each. The algorithms therefore work in phases: a phase
branches until every component has at most $5/6$ of the vertices that
the phase started with, and each component then starts a new phase.
Hence every branch of the recursion consists of $\Oh(\log n)$ phases
with $\Oh(\log n)$ selections each, which yields quasipolynomial
running time. Following Bergougnoux, Korhonen, and Razgon~\cite{BKR},
the algorithms find suitable choices by exhaustive search, so they do
not need a branch decomposition. \Cref{subsec:br-framework} sets up the
framework, with vertices as choices, and states \cref{lem:br-depth}.
\Cref{subsec:br-mwis} proves part~\ref{item:alg-cmso}
of~\cref{thm:algos}, \cref{subsec:br-depth-proof}
proves \cref{lem:br-depth}, and \cref{subsec:br-list3} adapts the
framework to list instances and proves part~\ref{item:alg-list3}.

\subsection{Framework}\label{subsec:br-framework}

\paragraph{Instances and successors.}
Fix an integer $d\ge1$. An \emph{instance} is a pair
$\mathcal I=(F,\ell)$, where $F$ is a graph and
$\ell\colon V(F)\to[d]$. The vertices and the components of
$\mathcal I$ are those of $F$, and we write $V(\mathcal I)=V(F)$; a
vertex $u$ of $\mathcal I$ has $\ell(u)$ \emph{lives}. The
\emph{choices} for $\mathcal I$ are its vertices. Let $v$ be a vertex
of $\mathcal I$. \emph{Excluding} $v$ gives the instance
$\mathcal I_v^-=(F-v,\ell)$. \emph{Selecting} $v$ gives the instance
$\mathcal I_v^+$ obtained from $\mathcal I_v^-$ by taking one life from
every neighbor of $v$ and deleting the neighbors left without lives.
These two instances are the \emph{successors} of $\mathcal I$ at $v$. The guiding
example is \MIS, where every vertex has one life: selecting $v$ puts
$v$ into the independent set and deletes $N_F[v]$, and excluding $v$
deletes $v$.

The \emph{measure} of $\mathcal I$ is its total number of lives,
$\mu(\mathcal I)=\sum_{u\in V(F)}\ell(u)$. As every vertex has between
$1$ and $d$ lives, we have
$|V(\mathcal I)|\le\mu(\mathcal I)\le d\,|V(\mathcal I)|$; in
particular, $\mathcal I$ has at most $\mu(\mathcal I)$ choices. Neither
successor at $v$ contains $v$, and no vertex gains a life, so
$\mu(\mathcal I_v^+)\le\mu(\mathcal I_v^-)=\mu(\mathcal I)-\ell(v)<\mu(\mathcal I)$.

\paragraph{Sub-instances.}
An instance $(F',\ell')$ is a \emph{sub-instance} of an instance
$(F,\ell)$, written $(F',\ell')\preceq(F,\ell)$, if $F'$ is an induced
subgraph of $F$ and $\ell'(u)\le\ell(u)$ for every $u\in V(F')$. For
an instance $\mathcal I=(F,\ell)$ and a set $U\subseteq V(F)$, the
\emph{restriction} $\mathcal I|_U=(F[U],\ell|_U)$ is a sub-instance
of~$\mathcal I$. Let $\mathcal J\preceq\mathcal I$. The following
properties hold.
\begin{enumerate}[label=(S\arabic*)]
\item\label{item:br-sub-succ} Every successor of $\mathcal I$ is a
sub-instance of $\mathcal I$.
\item\label{item:br-sub-both} If $v$ is a choice for $\mathcal J$, then
$\mathcal J_v^-\preceq\mathcal I_v^-$ and
$\mathcal J_v^+\preceq\mathcal I_v^+$.
\item\label{item:br-sub-excl} If $v$ is a choice for $\mathcal I$ but
not for $\mathcal J$, then $\mathcal J\preceq\mathcal I_v^-$.
\end{enumerate}
Properties~\ref{item:br-sub-succ} and~\ref{item:br-sub-excl} are
immediate. For~\ref{item:br-sub-both}, let $F'$ and $F$ be the graphs
of $\mathcal J$ and $\mathcal I$, and let $v\in V(F')$. Then
$N_{F'}(v)=N_F(v)\cap V(F')$, and every vertex of $F'$ with one life
in $\mathcal I$ has one life in $\mathcal J$. So every vertex of $F'$
deleted in $\mathcal I_v^+$ is deleted in $\mathcal J_v^+$, and every
other neighbor of $v$ in $F'$ loses one life in both.

\paragraph{Branching depth.}
Fix an integer $N\ge1$. An instance is \emph{terminal at scale $N$} if
each of its components has at most $5N/6$ vertices; every sub-instance
of a terminal instance is terminal. A non-terminal instance has a
vertex, and hence a choice. So we can define the \emph{branching depth}
$h_N(\mathcal I)$ by induction on $\mu(\mathcal I)$ as follows:
\begin{equation}\label{eq:br-recurrence}
 h_N(\mathcal I)=
 \begin{cases}
 0,&\text{if $\mathcal I$ is terminal at scale $N$},\\[1mm]
 \displaystyle\min_{v\in V(\mathcal I)}
 \max\bigl\{h_N(\mathcal I_v^-),\,1+h_N(\mathcal I_v^+)\bigr\},
 &\text{otherwise}.
 \end{cases}
\end{equation}
Informally, $h_N(\mathcal I)$ is the worst-case number of selections
needed to reach terminal instances by branching with optimal choices.

\begin{lemma}\label{lem:br-search}
Let $N\ge1$.
\begin{enumerate}[label=(\alph*)]
\item\label{item:br-monotone} If $\mathcal J\preceq\mathcal I$, then
$h_N(\mathcal J)\le h_N(\mathcal I)$.
\item\label{item:br-test} Given an instance $\mathcal I$ and
$b\in\Nzero$, one can decide whether $h_N(\mathcal I)\le b$ in time
$(\mu(\mathcal I)+2)^{\Oh(b+1)}$. If $\mathcal I$ is not terminal at
scale $N$ and $h_N(\mathcal I)\le b$, the algorithm also returns a
choice $v$ with $h_N(\mathcal I_v^-)\le b$ and
$h_N(\mathcal I_v^+)\le b-1$.
\end{enumerate}
\end{lemma}

\begin{proof}
We prove~\ref{item:br-monotone} by induction on $\mu(\mathcal I)$. If
$\mathcal J$ is terminal, then $h_N(\mathcal J)=0$. Otherwise,
$\mathcal I$ is not terminal either, and we let $v$ be a choice for
$\mathcal I$ attaining the minimum in~\eqref{eq:br-recurrence}. If $v$
is a choice for $\mathcal J$, then~\ref{item:br-sub-both} and the
induction hypothesis give
\[
 h_N(\mathcal J)
 \le\max\bigl\{h_N(\mathcal J_v^-),1+h_N(\mathcal J_v^+)\bigr\}
 \le\max\bigl\{h_N(\mathcal I_v^-),1+h_N(\mathcal I_v^+)\bigr\}
 =h_N(\mathcal I).
\]
Otherwise, $\mathcal J\preceq\mathcal I_v^-$
by~\ref{item:br-sub-excl}, and the induction hypothesis gives
$h_N(\mathcal J)\le h_N(\mathcal I_v^-)\le h_N(\mathcal I)$.

For~\ref{item:br-test}, we follow~\cite[Section~4.1 of the full
version]{BKR} and define a recursive procedure
$\mathsf{Test}[\mathcal I;N,b]$ that answers yes or no; at an instance
that is not terminal, a yes answer also returns a choice.
\begin{enumerate}[label=(\roman*)]
\item\label{item:br-test-base} If $\mathcal I$ is terminal, return
yes. Otherwise, if $b=0$, return no.
\item\label{item:br-test-select} Run
$\mathsf{Test}[\mathcal I_v^+;N,b-1]$ for the choices $v$ for
$\mathcal I$ one by one. If all answers are no, return no. Otherwise,
let $v$ be the first choice with answer yes.
\item\label{item:br-test-exclude} Return the answer of
$\mathsf{Test}[\mathcal I_v^-;N,b]$, together with $v$ if this answer
is yes.
\end{enumerate}
We show by induction on $\mu(\mathcal I)$ that the answers are
correct. In step~\ref{item:br-test-base}, this holds since
$h_N(\mathcal I)=0$ if $\mathcal I$ is terminal, and
$h_N(\mathcal I)\ge1$ otherwise. A no answer in
step~\ref{item:br-test-select} is correct
by~\eqref{eq:br-recurrence}, and a no answer in
step~\ref{item:br-test-exclude} is correct, since
$h_N(\mathcal I)\ge h_N(\mathcal I_v^-)>b$ by~\ref{item:br-sub-succ}
and~\ref{item:br-monotone}. A yes answer in
step~\ref{item:br-test-exclude} gives $h_N(\mathcal I_v^-)\le b$ and
$h_N(\mathcal I_v^+)\le b-1$, and hence $h_N(\mathcal I)\le b$.

Every recursive call decreases $\mu$, and $\mathcal I$ has at most
$\mu(\mathcal I)$ choices. Hence the maximum running time $T(m,b)$ on
instances $\mathcal I$ with $\mu(\mathcal I)\le m$ satisfies
$T(m,b)\le T(m-1,b)+m\cdot T(m-1,b-1)+m^{\Oh(1)}$, which gives
$T(m,b)\le(m+2)^{\Oh(b+1)}$ by summing over $m$ and induction
on~$b$.
\end{proof}

We prove the following key lemma in~\cref{subsec:br-depth-proof}.

\begin{lemma}\label{lem:br-depth}
Let $t\ge2$, $k\ge0$, and $d\ge1$, and let
$C_{\ref{lem:br-depth}}(t,k,d)=73t^2(k+1)(td+1)(2d+1)$. Let
$\mathcal I$ be an instance with $n\ge1$ vertices whose graph $F$
satisfies $\branchpi_{P_t}(F)\le k$. Then
$h_n(\mathcal I)\le C_{\ref{lem:br-depth}}(t,k,d)\cdot\ln(n+1)$.
\end{lemma}

\paragraph{Recursion scheme.}
Both algorithms in~\cref{thm:algos} follow the same
recursion scheme. Let $G$ be the input graph and $n=|V(G)|$; we assume
that $n\ge2$, as smaller inputs are trivial.
The algorithm fixes some $d$ and uses instances whose graphs are
induced subgraphs of $G$. Let $C=C_{\ref{lem:br-depth}}(t,k,d)$.

A recursive call handles an instance $\mathcal I$ together with a
\emph{scale} $N$ and a \emph{budget} $b$; we write $[\mathcal I;N,b]$.
For an instance $\mathcal I$ with $N\ge1$ vertices, we abbreviate
$[\mathcal I;N,\lceil C\ln(N+1)\rceil]$ to $[\mathcal I]$.
Calls on instances without vertices are leaves; the algorithm computes
their output directly. Every other call performs one of the following
two steps.
\begin{itemize}
\item A \emph{branching step}, if $\mathcal I$ is not terminal at
scale $N$. It runs $\mathsf{Test}[\mathcal I;N,b]$. If the answer is
no, the whole algorithm stops and reports that
$\branchpi_{P_t}(G)>k$. Otherwise, it obtains a choice $v$ from the
test, and it makes \emph{exclusion calls} $[\mathcal J;N,b]$ with
$\mathcal J\preceq\mathcal I_v^-$ and \emph{selection calls}
$[\mathcal J;N,b-1]$ with $\mathcal J\preceq\mathcal I_v^+$.
\item A \emph{component step}, if $\mathcal I$ is terminal at scale
$N$. For every component $K$ of $\mathcal I$, it makes the call
$[\mathcal I|_{V(K)}]$.
\end{itemize}
The initial call is $[\mathcal I_0]$ for an instance $\mathcal I_0$
with at least one vertex. The initial call and the calls made by
component steps are said to \emph{begin a phase}.

\begin{lemma}\label{lem:br-phases}
Consider an algorithm following the recursion scheme.
\begin{enumerate}[label=(\alph*)]
\item\label{item:br-phase-invariant} If $\branchpi_{P_t}(G)\le k$,
then every call $[\mathcal I;N,b]$ satisfies $h_N(\mathcal I)\le b$.
In particular, every test answers yes, so the algorithm stops only if
$\branchpi_{P_t}(G)>k$.
\item\label{item:br-phase-count} Every path in the recursion tree that
starts at the initial call contains at most $dn$ exclusion calls,
$\Oh(\log n)$ calls beginning a phase, and $\Oh_{t,k,d}(\log^2n)$
selection calls, and every test takes time $n^{\Oh_{t,k,d}(\log n)}$.
\end{enumerate}
\end{lemma}

\begin{proof}
For~\ref{item:br-phase-invariant}, suppose that
$\branchpi_{P_t}(G)\le k$; we use induction along the recursion tree.
Let $[\mathcal I;N,b]$ begin a phase, and let $F$ be the graph of
$\mathcal I$, so that $|V(F)|=N$ and $b=\lceil C\ln(N+1)\rceil$.
Heredity~\cite[Lemma~2.6(2)]{NRIII} gives $\branchpi_{P_t}(F)\le k$,
so \cref{lem:br-depth} gives $h_N(\mathcal I)\le C\ln(N+1)\le b$. Now
consider a branching step at a call $[\mathcal I;N,b]$ with
$h_N(\mathcal I)\le b$. By~\cref{lem:br-search}\ref{item:br-test}, its
test answers yes and returns a choice $v$ with
$h_N(\mathcal I_v^-)\le b$ and $h_N(\mathcal I_v^+)\le b-1$. Hence, all
exclusion and selection calls of this step satisfy the claim
by~\cref{lem:br-search}\ref{item:br-monotone}.

For~\ref{item:br-phase-count}, consider such a path. Along the path,
the measure of the instances never increases, and it decreases at
every exclusion or selection call, since the instance of such a call
is a sub-instance of a successor of the instance of its parent. As the
initial instance has measure at most $dn$, the path contains at most
$dn$ exclusion calls. Let $N_0,\ldots,N_p$ be the scales of the calls
beginning a phase on the path, in this order. Since every component of
an instance that is terminal at scale $N$ has at most $5N/6$ vertices,
we have $N_i\le(5/6)^in$, and hence $p=\Oh(\log n)$. Within a phase,
the budget starts at
$\lceil C\ln(N_i+1)\rceil\le\lceil C\ln(n+1)\rceil$, decreases by one
at every selection call, and never increases. It also stays
nonnegative, since a branching step at a call $[\mathcal I;N,b]$ makes
calls only if its test answers yes, and then $1\le h_N(\mathcal I)\le b$
by~\eqref{eq:br-recurrence} and~\cref{lem:br-search}\ref{item:br-test}.
Hence the path contains at most
$(p+1)\lceil C\ln(n+1)\rceil=\Oh_{t,k,d}(\log^2n)$ selection calls.
Finally, every test runs with budget at most $\lceil C\ln(n+1)\rceil$
on an instance $\mathcal I$ with
$\mu(\mathcal I)\le d\,|V(\mathcal I)|\le dn$, so it takes time
$n^{\Oh_{t,k,d}(\log n)}$ by~\cref{lem:br-search}\ref{item:br-test}.
\end{proof}

\subsection{Induced subgraphs of bounded treewidth}\label{subsec:br-mwis}

Fix $r$ and $\psi$, and let $(G,\wei)$ be the input. Recall
from~\cref{sec:prelim} that $|E(G')|\le\tw(G')\cdot|V(G')|$ for every
graph $G'$.

\paragraph{Representatives.}
We regard a graph containing a set $A$ of vertices as
\emph{$A$-boundaried} by naming each vertex of $A$. Two such graphs are
\emph{$(p,q)$-equivalent} if they satisfy the same $\mathsf{CMSO}_2$
sentences of quantifier rank at most $q$, with moduli at most $p$, in
this expanded language. Gluing two $A$-boundaried graphs means
identifying equally named vertices and taking the union of the edge
sets. Equivalence is preserved under gluing and under forgetting
names~\cite[Lemma~2.3]{LPR2026}.

Choose a sentence $\Theta_r$ expressing $\tw\le r$
\cite[Lemma~2.2]{LPR2026}, and fix $p$ and $q$ large enough for
$\psi\land\Theta_r$. For $A\subseteq X\cap Y$, we write
$X\equiv_A Y$ if $(G[X],A)$ and $(G[Y],A)$ are $(p,q)$-equivalent; if
moreover $\wei(X)\ge\wei(Y)$, we write $X\succeq_A Y$ and call $X$ an
\emph{$A$-representative} of $Y$. For fixed $r$, one can test in linear
time whether a graph has treewidth at most $r$~\cite{Bodlaender1996},
and if so, whether it satisfies a fixed $\mathsf{CMSO}_2$
sentence~\cite{Courcelle1990}; see also~\cite[Lemma~3.2]{BFK}.

\begin{lemma}[Lokshtanov, Pilipczuk, and Rz\k{a}\.{z}ewski~{\cite[Lemma~3.4]{LPR2026}}]\label{lem:br-compression}
For fixed $r$, $p$, and $q$, let $G$ be an $n$-vertex graph with a
vertex-weighting, let $A\subseteq V(G)$, and let
$\mathcal F\subseteq2^{V(G)}$ be such that $A\subseteq X$ and
$\tw(G[X])\le r$ for every $X\in\mathcal F$. Using
$(|\mathcal F|+n)^{\Oh(1)}$ arithmetic operations, one can find
$\mathcal F'\subseteq\mathcal F$ such that
\[
 |\mathcal F'|\le(|A|+2)^{\Oh(|A|+1)}\qquad\text{and}\qquad
 \forall X\in\mathcal F\ \exists X'\in\mathcal F'\colon\ X'\succeq_A X.
\]
\end{lemma}

For a family $\mathcal F$ of subsets of $V(G)$ that contain $A$, let
$\mathsf{Comp}_A(\mathcal F)$ be obtained by discarding the members $X$
with $\tw(G[X])>r$ and applying \cref{lem:br-compression}.

\paragraph{States.}
A \emph{state} is a triple $\mathcal R=(A,P,W)$ with
$P\subseteq A\subseteq V(G)$ and $W\subseteq V(G)\setminus A$: the set
$A$ contains the vertices already put into the solution, $P$ contains the \emph{pivots}, which
are the vertices selected so far, and $W$ contains the vertices that
are still available. We maintain
\begin{equation}\label{eq:br-state-invariants}
 \begin{aligned}
 |N_G(u)\cap P|&\le r &&\text{for every }u\in W,\\
 |N_G(u)\cap P|&\ge r+1 &&\text{for every }u\in A\setminus P,\\
 |A\setminus P|&\le r|P|.&&
 \end{aligned}
\end{equation}
The instance associated with $\mathcal R$ is
$\mathcal I(\mathcal R)=(G[W],\ell_{\mathcal R})$, where
$\ell_{\mathcal R}(u)=r+1-|N_G(u)\cap P|$ for $u\in W$.
By~\eqref{eq:br-state-invariants}, $\ell_{\mathcal R}(u)\in[r+1]$, so
we use $d=r+1$. Thus a vertex of $W$ loses a life whenever one of its
neighbors becomes a pivot; for $r=0$, every vertex has one life, as in
\MIS. A set $S$ is \emph{feasible at $\mathcal R$} if
$A\subseteq S\subseteq A\cup W$ and $\tw(G[S])\le r$.

\paragraph{Branching rules.}
Let $v\in W$ be the vertex chosen at a branching step on
$\mathcal I(\mathcal R)$. In this instance, the neighbors of $v$ with
one life form the set
\[
 D_v=\bigl\{u\in N_G(v)\cap W\bigm||N_G(u)\cap P|=r\bigr\}.
\]
Let
\[
 W_v=W\setminus(\{v\}\cup D_v)\qquad\text{and}\qquad
 \mathcal Z_v=\bigl\{Z\subseteq D_v\bigm||A\setminus P|+|Z|\le
 r(|P|+1)\bigr\}.
\]
We branch on whether the solution contains $v$.
\begin{itemize}
\item \emph{Excluding $v$.} Let
$\mathcal R_v^-=\bigl(A,P,W\setminus\{v\}\bigr)$. Every set feasible
at $\mathcal R$ that does not contain $v$ is feasible
at~$\mathcal R_v^-$.
\item \emph{Selecting $v$.} For $Z\in\mathcal Z_v$, let
$\mathcal R_{v,Z}^+=\bigl(A\cup\{v\}\cup Z,P\cup\{v\},W_v\bigr)$. Let
$S$ be feasible at $\mathcal R$ with $v\in S$, and let $Z=S\cap D_v$.
Every vertex of $(A\setminus P)\cup Z$ has at least $r+1$ neighbors in
$P\cup\{v\}$, and $G[A\cup\{v\}\cup Z]$ is an induced subgraph of
$G[S]$, so its treewidth is at most $r$. Hence
\[
 (r+1)\bigl(|A\setminus P|+|Z|\bigr)\le|E(G[A\cup\{v\}\cup Z])|
 \le r\bigl(|P|+1+|A\setminus P|+|Z|\bigr),
\]
so $|A\setminus P|+|Z|\le r(|P|+1)$. Thus $Z\in\mathcal Z_v$, and $S$
is feasible at $\mathcal R_{v,Z}^+$.
\end{itemize}
Conversely, every set feasible at a child is feasible at $\mathcal R$,
and~\eqref{eq:br-state-invariants} holds at every child. In
$\mathcal I(\mathcal R_{v,Z}^+)$, every neighbor of $v$ in $W_v$ has
one life fewer than in $\mathcal I(\mathcal R)$, and every other vertex
of $W_v$ has the same number of lives. Hence, independently of $Z$,
\begin{equation}\label{eq:br-child}
 \mathcal I(\mathcal R_v^-)=\mathcal I(\mathcal R)_v^-
 \qquad\text{and}\qquad
 \mathcal I(\mathcal R_{v,Z}^+)=\mathcal I(\mathcal R)_v^+.
\end{equation}

\paragraph{Recursive computation.}
We follow the recursion scheme of~\cref{subsec:br-framework}. A call
$[\mathcal R;N,b]$ handles the instance $\mathcal I(\mathcal R)$, so
$[\mathcal R]$ is the call
$[\mathcal R;|W|,\lceil C\ln(|W|+1)\rceil]$. The call computes a
family $\mathcal F[\mathcal R;N,b]$, or $\mathcal F[\mathcal R]$, of
subsets of $V(G)$ as follows.
\begin{enumerate}[label=(Step \arabic*)]
\item If $W=\varnothing$, the call is a leaf: return $\{A\}$ if
$\tw(G[A])\le r$, and $\varnothing$ otherwise.
\item If $\mathcal I(\mathcal R)$ is terminal at scale $N$, perform a
component step. Let $W_1,\ldots,W_m$ be the vertex sets of the
components of $G[W]$, and note that
$\mathcal I\bigl((A,P,W_i)\bigr)=\mathcal I(\mathcal R)|_{W_i}$.
Compute $\mathcal F_i=\mathcal F\bigl[(A,P,W_i)\bigr]$ for $i\in[m]$,
let $\mathcal X_0=\{A\}$, and compute
\[
 \mathcal X_i=\mathsf{Comp}_A
 \bigl(\{X\cup Y\mid X\in\mathcal X_{i-1},\ Y\in\mathcal F_i\}\bigr)
 \qquad\text{for }i\in[m].
\]
Return $\mathcal X_m$.
\item Otherwise, perform a branching step. If the test returns a
choice $v$, return
\[
 \mathsf{Comp}_A\Bigl(\mathcal F[\mathcal R_v^-;N,b]\cup
 \bigcup_{Z\in\mathcal Z_v}\mathcal F[\mathcal R_{v,Z}^+;N,b-1]\Bigr).
\]
By~\eqref{eq:br-child}, these are an exclusion call and selection
calls of the scheme.
\end{enumerate}
In every child call, the pair $(|W|,N)$ is lexicographically smaller
than at the parent: a branching step deletes $v$ from $W$, and a
component step either decreases $|W|$, or keeps $W$ and passes to the
scale $|W|\le5N/6<N$.

\begin{lemma}\label{lem:br-correctness}
Suppose that $\branchpi_{P_t}(G)\le k$. Then every member of
$\mathcal F[\mathcal R;N,b]$ is feasible at $\mathcal R=(A,P,W)$, and
every set feasible at $\mathcal R$ has an $A$-representative in
$\mathcal F[\mathcal R;N,b]$.
\end{lemma}

\begin{proof}
By~\cref{lem:br-phases}\ref{item:br-phase-invariant}, the algorithm
does not stop. The first assertion follows by induction on $(|W|,N)$,
as leaves return only feasible sets, every set feasible at a child is
feasible at $\mathcal R$, and $\mathsf{Comp}_A$ discards the sets
inducing treewidth greater than $r$. At a component step, every member
of $\mathcal F_i$ contains $A$ and is contained in $A\cup W_i$, so by
induction on $i$, every member of $\mathcal X_i$ contains $A$ and is
contained in $A\cup W_1\cup\cdots\cup W_i$; for $i=m$, this set is
$A\cup W$. For the second
assertion, we also use induction on $(|W|,N)$, and we fix a set $S$ feasible
at $\mathcal R$. Then $\tw(G[A])\le r$, and if $W=\varnothing$, then
$S=A$.

At a branching step, $S$ is feasible at $\mathcal R_v^-$ or at some
$\mathcal R_{v,Z}^+$, as shown above. By the induction hypothesis, the
family of the child with state $(A',P',W')$ contains an
$A'$-representative $X$ of $S$. As $A\subseteq A'$ and equivalence is preserved under
forgetting names, we have $X\succeq_A S$. As
$\tw(G[X])\le r$, $\mathsf{Comp}_A$ keeps some $X'\succeq_A X$, and
then $X'\succeq_A S$.

At a component step, let
$T_i=A\cup\bigl(S\cap(W_1\cup\cdots\cup W_i)\bigr)$ for
$0\le i\le m$. As $A\cup(S\cap W_i)$ is feasible at $(A,P,W_i)$, the
induction hypothesis gives $Y_i\in\mathcal F_i$ with
$Y_i\succeq_A A\cup(S\cap W_i)$. We show by induction on $i$ that some
$X_i\in\mathcal X_i$ satisfies $X_i\succeq_A T_i$; for $i=m$, this
proves the lemma, as $T_m=S$. For $i=0$, take $X_0=A=T_0$. For
$i\ge1$, the set $X_{i-1}$ contains $A$ and is contained in
$A\cup W_1\cup\cdots\cup W_{i-1}$, as shown above, and $Y_i$ contains
$A$ and is contained in $A\cup W_i$. As the sets
$W_1\cup\cdots\cup W_{i-1}$ and $W_i$ are anticomplete,
$G[X_{i-1}\cup Y_i]$ and $G[T_i]$ are obtained by gluing along $A$.
Hence
\[
 X_{i-1}\cup Y_i\equiv_A T_i
 \qquad\text{and}\qquad
 \wei(X_{i-1}\cup Y_i)=\wei(X_{i-1})+\wei(Y_i)-\wei(A)\ge\wei(T_i).
\]
Since $T_i\subseteq S$, we have $G[T_i]\models\Theta_r$, so the
equivalence gives $\tw(G[X_{i-1}\cup Y_i])\le r$. Thus
$X_{i-1}\cup Y_i$ is not discarded, and $\mathsf{Comp}_A$ keeps some
$X_i\succeq_A X_{i-1}\cup Y_i$.
\end{proof}

\begin{proof}[Proof of~\cref{thm:algos}, part~\ref{item:alg-cmso}]
We make the initial call $[\mathcal R_0]$ for
$\mathcal R_0=(\varnothing,\varnothing,V(G))$, which
satisfies~\eqref{eq:br-state-invariants}.
By~\cref{lem:br-correctness}, for every set $S\subseteq V(G)$ with
$\tw(G[S])\le r$, the returned family contains an
$\varnothing$-representative of~$S$. We test $\psi$ on its members and
return one of maximum weight satisfying $\psi$, or report that none
exists. Since equivalence preserves $\psi$, the returned set is
optimal.

For the running time, note that,
by~\cref{lem:br-phases}\ref{item:br-phase-count}, there is
$\sigma=\Oh_{t,k,r}(\log^2n)$ such that every path in the recursion
tree that starts at the initial call contains at most $(r+1)n$
exclusion calls, at most $\sigma$ selection calls, and at most $\sigma$
calls beginning a phase. Consider such a path. Every selection call
adds exactly one vertex to $P$ and the set $Z$ to $A\setminus P$, and
no call removes vertices from these sets. So every call on the path
satisfies $|P|\le\sigma$, and hence $|A|\le(r+1)\sigma$
by~\eqref{eq:br-state-invariants}. The path is determined by its length, the positions of its selection calls
and of its calls beginning a phase, the components chosen at component
steps, and the sets $Z$ chosen at selection calls. Hence the recursion
tree has $n^{\Oh((r+2)\sigma)}=n^{\Oh_{t,k,r}(\log^2n)}$ calls. At
every call, $|A|\le(r+1)\sigma$, so every family returned by
$\mathsf{Comp}_A$ has at most $(|A|+2)^{\Oh_{r,\psi}(|A|+1)}$ members,
which is quasipolynomial in~$n$. Apart from the tests, every call
performs a number of operations that is polynomial in $n$, in the
number of its children, and in this bound, as a component step
performs at most $n$ merges. Together
with~\cref{lem:br-phases}\ref{item:br-phase-count}, this gives a
quasipolynomial number of graph operations and of additions
and comparisons of weights, and hence the asserted running time.
\end{proof}

\subsection{Proof of~\texorpdfstring{\cref{lem:br-depth}}{Lemma \getrefnumber{lem:br-depth}}}\label{subsec:br-depth-proof}

\Cref{lem:br-hitting} below concerns graphs only and describes where to
branch; it is the only part of the proof that uses the bound on
$\branchpi_{P_t}$. A potential argument then shows that branching there
makes progress. We use the following special case of our previous result, whose proof is a variant of the path
argument of Gy\'arf\'as~\cite{gyarfas1987problems}.

\begin{lemma}[Nikabadi and Rz\k{a}\.{z}ewski~{\cite[Lemma~5.2]{NRIII}}]\label{lem:br-clean-partition}
Let $t\ge3$, let $K$ be a connected graph with a vertex-weighting
$\wei$ such that $\wei(K)>0$, and let $(A,B)$ be a cut of $K$ with
$\wei(A),\wei(B)\le\wei(K)/2$ that no induced copy of $P_t$ crosses.
Then $K$ has an induced path $Q$ with at most $t-2$ vertices such that
$N_K[V(Q)]$ is a $1/2$-balanced separator of $(K,\wei)$.
\end{lemma}

\begin{lemma}\label{lem:br-hitting}
Let $t\ge2$ and $k\ge0$, and let $F$ be a graph with $n\ge2$ vertices
and $\branchpi_{P_t}(F)\le k$. Then $F$ has a cut $(A,B)$ such that for
every induced subgraph $F'$ of $F$ with a component on more than $5n/6$
vertices, there is a set $U\subseteq V(F')$ with $|U|\le t(k+1)$ such
that one of the following holds.
\begin{enumerate}[label=(H\arabic*)]
\item\label{item:br-H1} Some induced copy of $P_t$ in $F'$ crosses
$(A,B)$, and every such copy meets $N_{F'}[U]$.
\item\label{item:br-H2} There is a set $\mathcal E\subseteq A\times B$
with $|\mathcal E|>n^2/72$ such that for every $(x,y)\in\mathcal E$,
some induced $x$--$y$ path in $F'$ has fewer than $t$ vertices, and
every such path meets $N_{F'}[U]$.
\end{enumerate}
\end{lemma}

\begin{proof}
Fix a branch decomposition $\mathcal D$ of $F$ with
$\branchpi_{P_t}(F,\mathcal D)\le k$. By~\cref{lem:balanced-core},
applied with $W=V(F)$, some cut $(A,B)$ displayed by $\mathcal D$
satisfies $|A|,|B|\ge n/3$, and hence $|A|,|B|\le2n/3$. Let $F'$ be an
induced subgraph of $F$ with a component $K$ such that $|V(K)|>5n/6$.
Every induced $P_t$-packing in $F'$ whose members cross $(A,B)$ is also
such a packing in $F$, so it has at most $k$ members.

If some induced copy of $P_t$ in $F'$ crosses $(A,B)$, let $U$ be the
union of the vertex sets of the members of a maximal induced
$P_t$-packing in $F'$ whose members cross $(A,B)$. Then
$|U|\le kt\le t(k+1)$, and~\ref{item:br-H1} holds by maximality.

Otherwise, every induced path in $F'$ between a vertex of $A$ and a
vertex of $B$ has fewer than $t$ vertices, since otherwise its subpath
on $t$ vertices containing an edge between $A$ and $B$ would be an
induced copy of $P_t$ crossing $(A,B)$. Let $a_0=|V(K)\cap A|$ and
$b_0=|V(K)\cap B|$. As $|V(K)|>5n/6$ and $|A|,|B|\le2n/3$, we have
$a_0,b_0>n/6$. As $K$ is connected and meets both $A$ and $B$, some
edge of $K$ joins $A$ and $B$; this edge is an induced copy of $P_2$
crossing $(A,B)$, so $t\ge3$. We apply~\cref{lem:br-clean-partition}
to $K$, the cut $(V(K)\cap A,V(K)\cap B)$, and the vertex-weighting
$\wei$ that assigns $1/(2a_0)$ to every vertex in $V(K)\cap A$ and
$1/(2b_0)$ to every vertex in $V(K)\cap B$, so that both sides have
weight $1/2=\wei(K)/2$. We obtain an induced path $Q$ in $K$ with at
most $t-2$ vertices such that, for $U=V(Q)$, every component $K_i$ of
$K-N_K[U]$ has weight at most $1/2$, that is,
$\alpha_i+\beta_i\le1$, where $\alpha_i=|V(K_i)\cap A|/a_0$ and
$\beta_i=|V(K_i)\cap B|/b_0$. As $\sum_i\alpha_i\le1$ and
$\sum_i\beta_i\le1$, we obtain
$\sum_i\alpha_i\beta_i\le\sum_i(\alpha_i+\beta_i)^2/4\le\sum_i(\alpha_i+\beta_i)/4\le1/2$.
Let $\mathcal E$ be the set of pairs
$(x,y)\in(V(K)\cap A)\times(V(K)\cap B)$ such that no $K_i$ contains
both $x$ and $y$. Then
$|\mathcal E|=a_0b_0\bigl(1-\sum_i\alpha_i\beta_i\bigr)\ge a_0b_0/2>n^2/72$.
Let $(x,y)\in\mathcal E$. As $K$ is connected, there is an induced
$x$--$y$ path in $F'$, and it has fewer than $t$ vertices, as shown
above. Every $x$--$y$ path in $F'$ lies in $K$, so it meets
$N_K[U]=N_{F'}[U]$ by the choice of $\mathcal E$. Thus~\ref{item:br-H2}
holds.
\end{proof}

\begin{proof}[Proof of~\cref{lem:br-depth}]
Let $\tau=t(k+1)$ and $\Lambda=td$, and let
$C=C_{\ref{lem:br-depth}}(t,k,d)=73\tau(\Lambda+1)(t+2\Lambda)$. Let
$\mathcal I$ be an instance with $n$ vertices whose graph $F$ satisfies
$\branchpi_{P_t}(F)\le k$. Every instance with at most one vertex has
branching depth at most one at every scale, as both successors at its
vertex, if it has one, have no vertices and hence are terminal. As
$C\ln(n+1)\ge C\ln2\ge1$, we may thus assume that
$n\ge2$. Let $(A,B)$ be the cut given by~\cref{lem:br-hitting}.
We measure progress by the lives on the induced copies of $P_t$ that
cross $(A,B)$ and on the short induced paths from $A$ to $B$. While an
instance is not terminal, \cref{lem:br-hitting} gives a small set $U$
whose closed neighborhood meets enough of these paths that selecting a
suitable vertex of $U$ decreases the potential $\Phi$ defined below, a
logarithmic count of these lives, by at least one.

From now on, $\mathcal J$ denotes a sub-instance of $\mathcal I$, with
graph $F_{\mathcal J}$ and lives $\ell_{\mathcal J}$. For an induced
path $P$ of $F$, the number of \emph{lives on $P$} in $\mathcal J$ is
$\ell_{\mathcal J}(P)=\sum_{u\in V(P)}\ell_{\mathcal J}(u)$ if
$V(P)\subseteq V(F_{\mathcal J})$, that is, if $P$ is an induced path
of $F_{\mathcal J}$, and $\ell_{\mathcal J}(P)=0$ otherwise. If
$\mathcal J'\preceq\mathcal J$, then
$\ell_{\mathcal J'}(P)\le\ell_{\mathcal J}(P)$ for every $P$.

The following \emph{local progress} property is the only place where
we use how a selection acts on lives. Let $v$ be a vertex of
$\mathcal J$, and let $P$ be an induced path of $F_{\mathcal J}$ that
meets $N_{F_{\mathcal J}}[v]$. Then
\begin{equation}\label{eq:br-local-progress}
 \ell_{\mathcal J_v^+}(P)\le\ell_{\mathcal J}(P)-1.
\end{equation}
Indeed, choose $u\in V(P)\cap N_{F_{\mathcal J}}[v]$. Selecting $v$
deletes $u$ or takes one life from $u$, and no vertex gains a life, as
$\mathcal J_v^+\preceq\mathcal J$.

Let $\mathcal Q$ be a set of induced paths of $F$, each with at most
$t$ vertices. Let
$z_{\mathcal Q}(\mathcal J)=\sum_{P\in\mathcal Q}\ell_{\mathcal J}(P)$,
and let $\mathcal Q(\mathcal J)$ be the set of members of $\mathcal Q$
that are induced paths of $F_{\mathcal J}$. As every vertex has at most
$d$ lives, we have
$z_{\mathcal Q}(\mathcal J)\le\Lambda|\mathcal Q(\mathcal J)|$. We claim
that if $U\subseteq V(F_{\mathcal J})$ is such that
$\mathcal Q(\mathcal J)$ is nonempty and every member of
$\mathcal Q(\mathcal J)$ meets $N_{F_{\mathcal J}}[U]$, then
\begin{equation}\label{eq:br-claim}
 \sum_{v\in U}\Bigl(\ln\bigl(1+z_{\mathcal Q}(\mathcal J)\bigr)
 -\ln\bigl(1+z_{\mathcal Q}(\mathcal J_v^+)\bigr)\Bigr)
 \ge\frac1{\Lambda+1}.
\end{equation}
Indeed, by~\eqref{eq:br-local-progress} and the monotonicity of the
lives on paths, we have $z_{\mathcal Q}(\mathcal J_v^+)\le z_{\mathcal Q}(\mathcal J)$ for
every $v\in U$, and
$\sum_{v\in U}\bigl(z_{\mathcal Q}(\mathcal J)-z_{\mathcal Q}(\mathcal J_v^+)\bigr)\ge|\mathcal Q(\mathcal J)|$.
As $\ln(1+z)-\ln(1+z')\ge(z-z')/(1+z)$ for $0\le z'\le z$, the
left-hand side of~\eqref{eq:br-claim} is at least
$|\mathcal Q(\mathcal J)|/\bigl(1+\Lambda|\mathcal Q(\mathcal J)|\bigr)\ge1/(\Lambda+1)$.

Let $\mathcal P$ be the set of induced copies of $P_t$ in $F$ that
cross $(A,B)$, and for $(x,y)\in A\times B$, let $\mathcal P_{xy}$ be
the set of induced $x$--$y$ paths in $F$ with fewer than $t$ vertices.
Let
\[
 \Phi(\mathcal J)=\tau(\Lambda+1)\Bigl(\ln\bigl(1+z_{\mathcal P}(\mathcal J)\bigr)
 +\frac{72}{n^2}\sum_{(x,y)\in A\times B}
 \ln\bigl(1+z_{\mathcal P_{xy}}(\mathcal J)\bigr)\Bigr).
\]
By the monotonicity of the lives on paths, no summand of $\Phi$
increases when
$\mathcal J$ is replaced by a sub-instance of $\mathcal J$. We have
$|\mathcal P|\le n^t$, $|\mathcal P_{xy}|\le n^t$, and
$|A\times B|\le n^2$, and
$\ln(1+\Lambda n^t)\le\ln(1+\Lambda)+t\ln(n+1)\le(t+2\Lambda)\ln(n+1)$.
Hence $\Phi(\mathcal I)\le73\tau(\Lambda+1)\ln(1+\Lambda n^t)\le C\ln(n+1)$.

It thus suffices to show that $h_n(\mathcal J)\le\Phi(\mathcal J)$
for every $\mathcal J\preceq\mathcal I$. We use induction on
$\mu(\mathcal J)$. If $\mathcal J$ is terminal at scale $n$, then
$h_n(\mathcal J)=0\le\Phi(\mathcal J)$. Otherwise, we find below a
vertex $v$ of $\mathcal J$ such that
\begin{equation}\label{eq:br-drop}
 \Phi(\mathcal J_v^+)\le\Phi(\mathcal J)-1.
\end{equation}
As $\mathcal J_v^-$ and $\mathcal J_v^+$ are sub-instances of
$\mathcal J$, and hence of $\mathcal I$, and
$\Phi(\mathcal J_v^-)\le\Phi(\mathcal J)$, the induction hypothesis
then gives
\[
 h_n(\mathcal J)
 \le\max\bigl\{h_n(\mathcal J_v^-),1+h_n(\mathcal J_v^+)\bigr\}
 \le\max\bigl\{\Phi(\mathcal J_v^-),1+\Phi(\mathcal J_v^+)\bigr\}
 \le\Phi(\mathcal J).
\]
As $\mathcal J$ is not terminal, $F_{\mathcal J}$ has a component on
more than $5n/6$ vertices, so~\cref{lem:br-hitting} applies to
$F'=F_{\mathcal J}$ and gives a set $U\subseteq V(F_{\mathcal J})$ with
$|U|\le\tau$. We show that
\begin{equation}\label{eq:br-sum}
 \sum_{v\in U}\bigl(\Phi(\mathcal J)-\Phi(\mathcal J_v^+)\bigr)\ge\tau;
\end{equation}
then some $v\in U$ satisfies~\eqref{eq:br-drop}, as $|U|\le\tau$. As
no summand of $\Phi$ increases, it suffices to consider some of them.
If~\ref{item:br-H1} holds, then $\mathcal P(\mathcal J)$ is the set of
induced copies of $P_t$ in $F_{\mathcal J}$ that cross $(A,B)$,
so~\eqref{eq:br-claim} applies to $\mathcal Q=\mathcal P$, and the first
summand of $\Phi$ contributes at least $\tau(\Lambda+1)/(\Lambda+1)=\tau$
to the left-hand side of~\eqref{eq:br-sum}. If~\ref{item:br-H2} holds,
then for every $(x,y)\in\mathcal E$, the set
$\mathcal P_{xy}(\mathcal J)$ consists of the induced $x$--$y$ paths in
$F_{\mathcal J}$ with fewer than $t$ vertices, so~\eqref{eq:br-claim}
applies to $\mathcal Q=\mathcal P_{xy}$. Summing over
$(x,y)\in\mathcal E$, the corresponding summands of $\Phi$ contribute
at least $\tau(\Lambda+1)\cdot72|\mathcal E|/\bigl(n^2(\Lambda+1)\bigr)>\tau$.
\end{proof}

\subsection{List \texorpdfstring{$3$}{3}-Coloring}\label{subsec:br-list3}

\paragraph{List instances.}
A \emph{list instance} is a pair $\mathcal I=(F,L)$, where $F$ is a
graph and $L\colon V(F)\to2^{[3]}$ satisfies $|L(u)|\ge2$ for every
$u\in V(F)$; as before, $V(\mathcal I)=V(F)$. For a graph $F$ and any
map $L\colon V(F)\to2^{[3]}$, let $\mathcal N(F,L)$ be the list
instance obtained from $(F,L)$ by deleting all vertices $u$ with
$|L(u)|\le1$. The \emph{choices} for $\mathcal I$ are the pairs $(v,c)$
with $v\in V(F)$ and $c\in L(v)$; we call $(v,c)$ a choice
\emph{at}~$v$. For a choice $a=(v,c)$, let $L_a^-$ be obtained from $L$
by removing $c$ from $L(v)$, and let $L_a^+$ be the map on
$V(F)\setminus\{v\}$ obtained from $L$ by removing $c$ from the lists
of all neighbors of~$v$. \emph{Excluding} $a$ gives the list instance
$\mathcal I_a^-=\mathcal N(F,L_a^-)$, and \emph{selecting} $a$ gives
$\mathcal I_a^+=\mathcal N(F-v,L_a^+)$; these are the
\emph{successors} of $\mathcal I$ at $a$. A list instance $(F',L')$ is
a \emph{sub-instance} of a list instance $(F,L)$, written
$(F',L')\preceq(F,L)$, if $F'$ is an induced subgraph of $F$ and
$L'(u)\subseteq L(u)$ for every $u\in V(F')$; restrictions are defined
as before. A vertex $u$ of $F$ has $|L(u)|-1\in\{1,2\}$ \emph{lives}
in $\mathcal I$, which is the number of colors that can be removed from
$L(u)$ before the color of $u$ is forced. As before, the
\emph{measure} of $\mathcal I$ is its total number of lives,
$\mu(\mathcal I)=\sum_{u\in V(F)}\bigl(|L(u)|-1\bigr)$.

\paragraph{Adapting the framework.}
The definitions of terminal instances, of $h_N$, of $\mathsf{Test}$,
and of the recursion scheme carry over verbatim to list instances, with
choices $a=(v,c)$ in place of vertices $v$; note that a list instance
with a vertex has a choice, and that a choice for a sub-instance of
$\mathcal I$ is a choice for $\mathcal I$.
Properties \ref{item:br-sub-succ}--\ref{item:br-sub-excl} follow from
$\mathcal N(\mathcal J)=\mathcal J$ and the observation that
$\mathcal N(F',L')\preceq\mathcal N(F,L)$ whenever $F'$ is an induced
subgraph of $F$ and $L'(u)\subseteq L(u)$ for every $u\in V(F')$;
in~\ref{item:br-sub-excl}, note that if $a=(v,c)$ and $v$ is a vertex
of $\mathcal J$, then $c$ is not in the list of $v$ in $\mathcal J$.
Excluding a choice at $v$ takes one life from $v$, selecting it
deletes $v$, and no vertex gains a life. Hence every successor $\mathcal J$ of $\mathcal I$ satisfies
$\mu(\mathcal J)<\mu(\mathcal I)$. Moreover, $\mathcal I$ has
$\sum_{u\in V(F)}|L(u)|=|V(\mathcal I)|+\mu(\mathcal I)\le2\mu(\mathcal I)$
choices. As the proof of~\cref{lem:br-search} uses only these facts,
the lemma holds for list instances. The following lemma
replaces~\cref{lem:br-depth}.

\begin{lemma}\label{lem:br-list-depth}
Let $t\ge2$ and $k\ge0$, and let $\mathcal I$ be a list instance with
$n\ge1$ vertices whose graph $F$ satisfies $\branchpi_{P_t}(F)\le k$.
Then $h_n(\mathcal I)\le3C_{\ref{lem:br-depth}}(t,k,2)\cdot\ln(n+1)$.
\end{lemma}

\begin{proof}
We repeat the proof of~\cref{lem:br-depth} with $d=2$, using the lives
of list instances; we only describe the changes. A list instance with
at most one vertex still has branching depth at most one at every
scale: selecting a choice at its vertex leaves no vertices, and
excluding it leaves at most one vertex, so this follows by induction
on $\mu$. Lives do not increase
when passing to a sub-instance, so the lives on paths and the summands
of $\Phi$ are monotone as before. The local progress
property~\eqref{eq:br-local-progress} becomes the following: if $P$ is
an induced path of $F_{\mathcal J}$ that meets $N_{F_{\mathcal J}}[v]$,
then some choice $a$ at $v$ satisfies
$\ell_{\mathcal J_a^+}(P)\le\ell_{\mathcal J}(P)-1$. Indeed, choose
$u\in V(P)\cap N_{F_{\mathcal J}}[v]$ and a color $c$ that belongs to
the lists of both $u$ and $v$ in $\mathcal J$; it exists since both
lists contain at least two of the three colors. Selecting $a=(v,c)$
deletes $u$, or removes $c$ from the list of $u$ and hence takes one
life from $u$, while no vertex gains a life.
In~\eqref{eq:br-claim} and~\eqref{eq:br-sum}, we sum over the at most
$3|U|\le3\tau$ choices at the vertices of $U$ instead of over the
vertices of $U$. Then some such choice $a$ satisfies
$\Phi(\mathcal J_a^+)\le\Phi(\mathcal J)-1/3$, so the induction gives
$h_n(\mathcal J)\le3\Phi(\mathcal J)$ for every
$\mathcal J\preceq\mathcal I$. In particular,
$h_n(\mathcal I)\le3\Phi(\mathcal I)\le3C_{\ref{lem:br-depth}}(t,k,2)\cdot\ln(n+1)$.
\end{proof}

We use the recursion scheme with list instances and with
$3C_{\ref{lem:br-depth}}(t,k,2)$ in place of $C$.
Then~\cref{lem:br-phases} and its proof carry over verbatim,
with~\cref{lem:br-list-depth} in place of~\cref{lem:br-depth}.

\paragraph{The algorithm.}
For a graph $F$ and a map $L\colon V(F)\to2^{[3]}$, a \emph{list
coloring} of $(F,L)$ is a proper coloring $f$ of $F$ with
$f(u)\in L(u)$ for every $u\in V(F)$. The \emph{reduction} of $(F,L)$
repeats the following while some vertex $u$ satisfies $|L(u)|\le1$: if
$L(u)=\varnothing$, it stops and reports that $(F,L)$ has no list
coloring, and if $L(u)=\{c\}$, it records the color $c$ for $u$,
deletes $u$, and removes $c$ from the lists of the neighbors of $u$.
Every list coloring assigns $c$ to a vertex $u$ with $L(u)=\{c\}$.
Hence, if the reduction does not stop, then it yields a list instance
$\rho(F,L)$ such that every list coloring of $\rho(F,L)$, together
with the recorded colors, is a list coloring of $(F,L)$, and $(F,L)$
has a list coloring only if $\rho(F,L)$ has one. As the reduction only
deletes vertices and colors, we have $\rho(F,L)\preceq\mathcal N(F,L)$.

\begin{proof}[Proof of~\cref{thm:algos}, part~\ref{item:alg-list3}]
A call $[\mathcal I;N,b]$ on a list instance $\mathcal I=(F,L)$
computes a Boolean value $\mathsf{Col}[\mathcal I;N,b]$, or
$\mathsf{Col}[\mathcal I]$ for the call $[\mathcal I]$, which says
whether $\mathcal I$ has a list coloring, as follows.
\begin{itemize}
\item If $V(F)=\varnothing$, return yes.
\item If $\mathcal I$ is terminal at scale $N$, perform a component
step: for the components $K_1,\ldots,K_m$ of $F$, return
\[
 \bigwedge_{i=1}^m\mathsf{Col}\bigl[\mathcal I|_{V(K_i)}\bigr].
\]
\item Otherwise, perform a branching step. If the test returns a
choice $a=(v,c)$, return
\[
 \mathsf{Col}\bigl[\rho(F,L_a^-);N,b\bigr]\ \vee\
 \mathsf{Col}\bigl[\rho(F-v,L_a^+);N,b-1\bigr],
\]
where a term is no if the corresponding reduction stops.
\end{itemize}
Since $\rho(F,L_a^-)\preceq\mathcal I_a^-$ and
$\rho(F-v,L_a^+)\preceq\mathcal I_a^+$, these are an exclusion call and
a selection call of the scheme. If the reduction of the input $(G,L)$
stops, we answer no. Otherwise, we answer yes if $\rho(G,L)$ has no
vertices, and $\mathsf{Col}[\rho(G,L)]$ otherwise.

Suppose that $\branchpi_{P_t}(G)\le k$, so that the algorithm does not
stop by~\cref{lem:br-phases}\ref{item:br-phase-invariant}. For a choice $a=(v,c)$, the list
colorings $f$ of $(F,L)$ with $f(v)\ne c$ are exactly the list
colorings of $(F,L_a^-)$, and those with $f(v)=c$ are exactly the
extensions of the list colorings of $(F-v,L_a^+)$ by $f(v)=c$.
Moreover, $(F,L)$ has a list coloring if and only if the restriction to
each component of $F$ has one. Together with the properties of the
reduction, this shows by induction on $(\mu(\mathcal I),N)$, in
lexicographic order, that $\mathsf{Col}[\mathcal I;N,b]$ is correct;
note that a branching step decreases $\mu$, and a component step either
decreases $\mu$ or keeps the instance and decreases the scale. A list
coloring of $G$ can be reconstructed from the recorded colors and the
children answering yes.

For the running time, consider a path in the recursion tree that
starts at the initial call.
By~\cref{lem:br-phases}\ref{item:br-phase-count}, it contains at most
$2n$ exclusion calls, $\Oh_{t,k}(\log^2n)$ selection calls, and
$\Oh(\log n)$ calls beginning a phase. The path is determined by its
length, the positions of its selection calls and of its calls beginning
a phase, and the components chosen at component steps. Hence the
recursion tree has $n^{\Oh_{t,k}(\log^2n)}$ calls. Every reduction
takes polynomial time, and every test takes time $n^{\Oh_{t,k}(\log n)}$
by~\cref{lem:br-phases}\ref{item:br-phase-count}. This proves the
quasipolynomial running time.
\end{proof}

\bibliographystyle{abbrvurl}
\bibliography{ref}

\end{document}